\documentclass{amsart}
\usepackage{amsmath,amssymb,amsthm,graphicx,amsrefs} 

\usepackage{tikz-cd}

\newcommand{\edge}[1]{\stackrel{#1}{\rule[3pt]{2em}{.5pt}}}

\newcommand{\arr}{\longrightarrow}

\newcommand{\F}{\mathbb{F}}
\newcommand{\E}{\mathbb{E}}
\newcommand\Id{{\mathsf{Id}}}
  
\newtheorem{maintheorem}{Theorem}
\newtheorem{theorem}{Theorem}[section]
\newtheorem{lemma}[theorem]{Lemma}
\newtheorem{proposition}[theorem]{Proposition}

\theoremstyle{definition}
\newtheorem{definition}[theorem]{Definition}

\begin{document}
\title{Groups of growth of order at most $\exp(n^{3/4{\scriptscriptstyle+\epsilon}})$}
\date{December 24, 2026}
\begin{abstract}
  We construct a $3$-generated group whose word growth function is larger than every polynomial, and smaller than $\exp(n^{3/4+\epsilon})$ for all $\epsilon>0$.
\end{abstract}

\author{Laurent Bartholdi}
\address[Laurent Bartholdi]{Institut Camille Jordan, Université de Lyon 1, France \textsl{and} Section de Mathématiques, Université de Genève, Suisse}
\email{laurent.bartholdi@gmail.com}

\author[V.~Ionin]{Vasily Ionin}
\address[Vasily Ionin]{Saint Petersburg Department of Steklov Mathematical
  Institute,\newline 27 Fontanka, St.~Petersburg, 191023, Russia}
\email{ionin.code@gmail.com}

\author[A.~Kuzminskiy]{Artem Kuzminskiy}
\author[R.~Mikhailov]{Roman Mikhailov}
\address[Artem Kuzminskiy and Roman Mikhailov]{Saint Petersburg State
  University,\newline 7--9 Universitetskaya Embankment, St.~Petersburg, 199034, Russia}
\email{artem.kuzminskiy@yandex.ru}

\author[V.~Nekrashevych]{Volodymyr V. Nekrashevych}
\address[Volodymyr Nekrashevych]{Texas A\&M University, College Station, USA}
\email{nekrashevych@gmail.com}

\author[T.~Zheng]{Tianyi Zheng}
\address[Tianyi Zheng]{University of California, San Diego, USA}
\email{zhengty04@gmail.com}

\thanks{Laurent Bartholdi gratefully acknowledges support from the SNSF Advanced Grant TMAG-2\_216487/1.\\
Volodymyr Nekrashevych was supported by the NSF grant  DMS-2604376.}

\maketitle

\section{Introduction}
\emph{Growth} is an important quasi-isometry invariant of finitely generated groups, introduced in the 1950's~\cite{svarts:growth}, and has attracted considerable attention since then, through two fundamental questions: (1) \emph{``which growth behaviour can a group exhibit ?''} and (2) \emph{``what does this entail on the group structure ?''}. For a chosen generating set $S$, it is the function
\[\gamma(n)=\#\{g\in G\colon g=s_1\cdots s_m,\;s_i\in S,m\le n\},\]
and if we declare $\gamma\preccurlyeq\delta$ whenever there exists $C$ with $\gamma(n)\le\delta(C n)$, and $\gamma\sim\delta$ if $\gamma\preccurlyeq\delta\preccurlyeq\gamma$, then the equivalence class of $\gamma$ is independent of the choice of $S$.

To the second question, a celebrated theorem by Gromov states that a group has polynomial growth if and only if it has a finite-index nilpotent subgroup~\cite{gromov:nilpotent}. A much easier fact is that a group of subexponential growth is amenable~\cite{folner:banach}. Beyond that not much is known in the super-polynomial regime what structural information on the group is provided by the growth function. Towards the first question, Grigorchuk exhibited a group $G_{012}$ with \emph{intermediate} growth: strictly between polynomial and exponential~\cite{grigorchuk:growth}, and then a continuum of groups $G_\omega$ of incomparable intermediate growth. The growth of $G_{012}$ satisfies
\[\exp(n^{\alpha-\epsilon})\preccurlyeq\gamma_{G_{012}}(n)\preccurlyeq\exp(n^\alpha),\quad\alpha=\frac{\log2}{\log2-\log\eta}\approx0.7674,\quad\eta^3+\eta^2+\eta=2,\]
for all $\epsilon>0$, see~\cites{bartholdi:upperbd,erschler-zheng:growth}, and every sufficiently regular function above $\gamma_{G_{012}}$ is the growth of a group~\cite{bartholdi-erschler:givengrowth}.

The gap conjecture of Grigorchuk~\cite{grigorchuk:gap}, which is still open, asks if having growth function slower than $e^{n^{1/2}}$ implies polynomial growth.  It was not even known if there are groups of growth strictly between polynomial and $\gamma_{G_{012}}$. The purpose of the present article is to exhibit groups with growth rates approaching $3/4$:
\begin{maintheorem}
  There exists a group of intermediate growth at most $\exp(n^{3/4+\epsilon})$ for all $\epsilon>0$.
\end{maintheorem}

In fact, we give first, in Section~\ref{sec:linear}, a family of groups $G_r$ whose growth rate is at most $\exp(n^{\alpha_r})$ for $\alpha_r\to3/4$, and already $\alpha_{10}<0.7674$. These groups are \emph{fragmentations} of an action of the dihedral group, and are defined by an action very close to Grigorchuk's examples; their number of generators increases linearly with $r$. The examples in Section~\ref{sec:3/4} are $3$-generated, as Grigorchuk's examples. 

The method of proof is an estimation of \emph{traverses} of words on Schreier graphs; it has its origins in~\cite{nekrashevych:palindromic}, is closely related to the inverted orbits of~\cite{bartholdi-erschler:permutational}, and is further developed in~\cite{bartholdi-n-z:lingrowth}. Compared to previous examples, the new feature is that these groups act on trees with large degrees, constructed with sufficiently many samples of certain random Schreier graphs, so that for an arbitrary word, one can compare the number of traverses to the expected behavior on a random Schreier graph. 

\subsection{AI use and authorship}
This text was written from scratch by humans, but the result itself, and the construction, were obtained by ChatGPT Astra 6.3 under extensive prompting. Naturally the humans take full responsibility for the text.

\section{Linear Schreier graphs and traverses}\label{sec:linear}

The groups from the first example belong to the following general class of self-similar groups. Let $d$ be an even number, and let $\mathsf{X}=\{1, 2, \ldots, d\}$. Consider the elementary 2-group $\F_2^r$, and a sequence $\Phi=(\phi_1, \ldots, \phi_{d/2-1})$ of epimorphisms $\phi_i\colon\F_2^r\arr\F_2$.

Every $h\in\F_2^r$ defines a permutation 
\[\sigma_h=(23)^{\phi_1(h)}(45)^{\phi_2(h)}\cdots(d-2, d-1)^{\phi_{d/2-1}(h)}\]
of $\mathsf{X}$.

Let $\phi\colon\F_2^r\to\F_2$ be the projection on the first coordinate (its choice is irrelevant). The group $G_\Phi$ is generated by involutions $a$ and $b_h$ for $h\in\F_2^r$, acting on $\mathsf{X}^*$ according to the recursion
\[a=(12)(34)\ldots (d-1, d),\qquad b_h=(a^{\phi(h)}, 1,  \ldots, 1, b_h)\sigma_h.\]

Here the notation $g=(g_1, g_2, \ldots, g_d)\sigma$ for a permutation $\sigma$ means that $g$ acts on words by the rule
\[(x_1x_2\ldots x_n)^g=x_1^\sigma (x_2x_3\ldots x_n)^{g_{x_1}}.\]

If $r=1$ and $\Phi=(\Id, \Id, \ldots, \Id)$, then $G_\Phi$ is an action of the dihedral group, given by the recursion
\[a=(12)(34)\ldots (d-1, d),\qquad b=(a, 1, \ldots, 1, b)(23)(45)\ldots (d-2, d-1).\]
This action coincides with the iterated monodromy group of the Chebyshev polynomial $T_d$.

All $G_\Phi$ are fragmentations of this iterated monodromy group in the sense of~\cite{nekrashevych:palindromic}*{Definition~3.4}. In particular, if the union of the kernels of $\phi_i$ is the whole group $\F_2^r$, then $G_\Phi$ is an infinite torsion group by~\cite{nekrashevych:palindromic}*{Theorem~4.1} and of intermediate word growth~\cite{nekrashevych:palindromic}*{Theorem~6.6}.

Recall that the \emph{Schreier graph} of a transitive action of a group $G$ on a set $\Omega$ with respect to a generating set $S$ is the graph with the set of vertices $\Omega$ in which for every $x\in \Omega$ and every $s\in S$ we have an arrow from $x$ to $x^s$ labelled by $s$. Since all generators in our paper will be involutions, our graph will be non-oriented.

It follows from the definitions that the Schreier graph of $G_\Phi$ on $\mathsf X$, with respect to the given generating set is a chain of vertices $1, 2, \ldots, d$. Every pair $\{2i-1, 2i\}$ is an edge labelled by $a$. Every pair of the form $\{2i, 2i+1\}$ is connected by edges labelled by all $b_h$ with $\phi_i(h)=1$, and there are loops at $2i,2i+1$ labelled by all $b_h$ with $\phi_i(h)=0$. We will represent this graph symbolically as
\begin{equation}
\label{eq:I}
1\edge{a}2\edge{\phi_1}3\edge{a}4\edge{\phi_2}\cdots\edge{\phi_{d/2-1}}(d-1)\edge{a}d.\end{equation}
Thus, $v_1\edge{\phi}v_2$ represents the graph with edges between $v_1$ and $v_2$ labelled by all $b_h$ with $\phi(h)=1$, and with loops at $v_1,v_2$ labelled by all $b_h$ with $\phi(h)=0$.

The sequence $\Phi$ is read on the above graph, if we specify which of the two terminal vertices  of the chain is the \emph{left end} (i.e., corresponding to $1$), and which is the \emph{right end} (i.e., corresponding to $d$). Therefore, if $I$ is a chain with direction, as above, then we also denote the group $G_\Phi$ by $G_I$.

The growth estimates for groups $G_I$ are proven using the technique of \emph{traverses} developed in~\cite{nekrashevych:simple}. See also~\cite{mattebon-nekrashevych-zheng:liouville}, where traverses are used to prove the Liouville property.

\begin{definition}
  We consider a Schreier graph $\Gamma$ and a subgraph $\Gamma'$ with some distinguished vertices $\partial\Gamma'$ called its \emph{boundary}. Let $w=s_1s_2\cdots s_n$ be a group word, with $s_i\in S\cup S^{-1}$. For two vertices $x_1, x_2\in\partial\Gamma'$, a \emph{$w$-traverse} from $x_1$ to $x_2$ is a subinterval $[i, j]$ of $\{1,\dots,n\}$ such that $x_1^{s_is_{i+1}\cdots s_j}=x_2$, and none of the vertices
\[x_1^{s_i}, x_1^{s_is_{i+1}}, \ldots, x_1^{s_is_{i+1}\cdots s_{j-1}}\]
belong to $\partial\Gamma'$. We denote by $T_{\Gamma'}(w)$ the number of $w$-traverses of $\Gamma'$, where $x_1,x_2$ are implicit.
\end{definition}

\begin{lemma}
\label{lem:durationestimate}
The sum of durations $j-i+1$ of all traverses $(i, j)$ of $\Gamma'$ for a word $w$ is at most $|I_\Phi|\cdot|w|$, where $|I_\Phi|$ is the number of vertices of $I_\Phi$, and $|w|$ is the length of $w$.
\end{lemma}

\begin{proof}
Let $x_1$ and $x_2$ be the start and stop vertices of traverses. For every traverse $[i, j]$, and every $i\le k\le j$, the vertex $x=x_1^{s_is_{i+1}\ldots s_{k-1}}$ uniquely determines the traverse, since $i$ is the largest index such that $x^{s_{k-1}^{-1}s_{k-2}^{-1}\cdots s_i^{-1}}=x_1$, and $j$ is the smallest index such that $x^{s_ks_{k+1}\ldots s_j}=x_2$. 

Consequently, the sum of durations of traverses is equal to the number of pairs $(k, x)$ such that there exists a traverse $(i, j)$ for which $i\le k\le j$ and $x=x_1^{s_is_{i+1}\ldots s_{k-1}}$. The number of such pairs is not larger than $|I_\phi|\cdot |w|$.
\end{proof}

Let $I_\Phi$ be the Scheier graph~\eqref{eq:I} of $G_\Phi$. Remove the loops at the terminal vertices $1$ and $d$, and call $\{1, d\}$ the boundary of the obtained subgraph. A \emph{traverse} of $I_\Phi$ is a traverse from $1$ to $d$.

\begin{theorem}
\label{th:grestimate}
Consider a sequence $\Phi=(\phi_1, \ldots, \phi_{d/2-1})$ of epimorphisms $\F_2^r\arr\F_2$. Let $S=\{a\}\cup B$, for $B=\{b_h\colon h\in\F_2^r\setminus\{0\}\}$, be the generating set of $G_\Phi$.

Suppose that there exists $\eta\in (0, 1)$ such that for every word $w\in\langle a\rangle*B$ we have
\[T_{I_\Phi}(w)\le\eta\cdot|w|,\]
where $|w|$ is the length of $w$.

Then the growth function $\gamma(n)$ of $G_\Phi$ satisfies
$\gamma(n)\le\exp(Cn^\alpha)$ for some $C>1$ and all $n\ge 1$, where
\[\alpha=\frac{\log d}{\log d-\log 2\eta}.\]
\end{theorem}

\begin{proof}
Consider $g=s_1s_2\ldots s_n\in G_\Phi$. Let $g|_x$, for $x\in\{1, 2, \ldots, d\}$ be the \emph{sections} of $g$, i.e., the elements of $G_\Phi$ defined by the condition
\[(xx_2x_3\ldots)^g=x^g(x_2x_3\ldots)^{g|_x}.\]

Consider the \emph{dual Moore diagram} defining the generating set $S$. It is the Schreier graph $I_\Phi$ in which we label an edge corresponding to the action of $s\in S$ at $x\in\mathsf{X}$ by the pair $(s, s|_x)$.

For every word $g=s_1s_2\ldots s_n$ and every $x\in\mathsf{X}$, the section $g|_x$ is equal to \[s_1|_xs_2|_{x_1}s_3|_{x_2}\cdots s_n|_{x_{n-1}},\]
for $x_i=x^{s_1s_2\cdots s_i}$, 
i.e., to the product of the second halves of the labels of the edges along the trajectory
\[x\edge{(s_1, s_1|_x)}x_1\edge{(s_2, s_2|_{x_1})}x_2\edge{(s_3, s_3|_{x_2})}\cdots\edge{(s_n, s_n|_{x_{n-1}})}x_n\]
associated with the action of the word $g$ starting from the vertex $x$.

According to the definition of $G_\Phi$, the second halves of the labels in the Moore diagram are all trivial, except for the loops labelled by $(b_h, a^{\phi(h)})$ at the left end of $I_\Phi$ and the loops labelled by $(b_h, b_h)$ at the right end. Since $b_{h_1}b_{h_2}=b_{h_1+h_2}$ and $a^2=1$, if the trajectory visits one of the ends of $I_\Phi$ twice in  a row, without visiting the other end in between, we get a cancellation in $g|_x$. It follows that the length of $g|_x$ after cancellations is at most 1, plus the number of $g$-traverses $[i, j]$ of $I_\Phi$ such that $x^{s_1s_2\cdots s_{i-1}}$ is the left end of $I_\Phi$, plus the corresponding number of $g^{-1}$-traverses (those that start at $d$ and end at $1$); and the numbers of $g$-traverses and $g^{-1}$-traverses differ by at most $1$. We get
\[\sum_{x\in\mathsf{X}}|g|_x|\le 2\eta|g|+2|\mathsf{X}|,\]
which finishes the proof, by~\cite{muchnik-p:growth}*{Theorem~2.1}.
\end{proof}

\section{Groups with growth at most $\exp(n^{3/4+\epsilon})$}\label{sec:3/4}
Fix some $r\ge 2$.
Let us define random Schreier intervals $I_k$, i.e., random sequences $\Phi$ of homomorphisms $\phi\colon\F_2^r\arr\F_2$ by the following inductive rule. 

We define $I_0$ as two vertices connected by an edge labelled by $a$. The subsequent intervals are defined by the rule
\[I_{k+1}=I_k\edge{\phi_k}I_k,\]
where $\phi_k$ are random independent elements of $Hom(\F_2^r, \F_2)\setminus\{0\}$ with uniform distribution. Note that the intervals $I_k$ are symmetric. 

In terms of the sequences $\Phi$, we start from the empty sequence, and then define
\[\Phi_{k+1}=(\Phi_k, \phi_k, \Phi_k).\]

Let, as before, $a$ and $B=\{b_h\colon h\in\F_2^r\}$ be the generators of $G_\Phi$.

\begin{proposition}
\label{pr:expectedcontraction}
For every word $w\in\langle a\rangle*B$, we have 
\[\E(T_{I_k}(w))\le\left(\frac{2^{r-1}}{2^r-1}\right)^k\cdot |w|.\]
\end{proposition}

\begin{proof}
Let $\widetilde I_k$ be the graph obtained by taking $|\F_2^r|$ copies $I_{k-1}\times\{g\}$ of the intervals $I_{k-1}$ and connecting their right vertices by a complete graph, the Cayley graph of $\F_2^r$ with its nonzero elements as generating set. For every non-zero homomorphism $\phi\colon\F_2^r\arr\F_2$, we get a natural covering map $\widetilde I_k\to I_{k-1}\edge{\phi} I_{k-1}^{-1}$, mapping $I_{k-1}\times\{g\}$ to the left half if $\phi(g)=0$, and to the right half, if $\phi(g)=1$.

A traverse of $\widetilde I_k$, for $w=s_1s_2\ldots s_n$, is now a subinterval $[i,  j]$ of $\{1, \ldots, n\}$ such that the trajectory of the left end of $I_{k-1}\times\{0\}$ of $\widetilde I_k$, under the action of the word $s_is_{i+1}\ldots s_j$ stays in the interior of $\widetilde I_k$, until the end, when it is the left end of $I_{k-1}\times\{g\}$ for some $g\ne 0$. We call the element $g$ the \emph{exit} of the traverse.

The lift of a traverse of $I_k$ under the covering $\widetilde I_k\arr I_k$ is a traverse of $\widetilde I_k$ with exit $g$ such that $\phi_{k-1}(g)=1$.  Conversely, the image of a traverse of $\widetilde I_k$ with exit $g$ such that $\phi_{k-1}(g)=1$ is a traverse of $I_k$.

For every given exit $g$, the probability that $\phi_{k-1}(g)=1$ is equal to $\frac{2^{r-1}}{2^r-1}$. Consequently, conditioned on $I_{k-1}$, the expectation of $T_{I_k}(w)$ is $\frac{2^{r-1}}{2^r-1}$ times the number of traverses of $\widetilde I_k$.

Suppose that $[i, j]$ is a traverse of $\widetilde I_k$, and let $j'$ be the first moment that it touches the right end of $I_{k-1}\times\{0\}$. Then $[i, j']$ is a traverse of $I_{k-1}$, and it uniquely determines the traverse $[i, j]$. Hence, the number of traverses of $\widetilde I_k$ is at most $T_{I_{k-1}}(w)$. We get
\[\E(T_{I_k}(w)\mid I_{k-1})\le \frac{2^{r-1}}{2^r-1} T_{\widetilde I_k}(w)\le \frac{2^{r-1}}{2^r-1} T_{I_{k-1}}(w),\]
which implies
\[\E(T_{I_k}(w))\le \frac{2^{r-1}}{2^r-1} \E(T_{I_{k-1}}(w)),\]
and the proof is finished, since $T_{I_0}(w)\le |w|$.
\end{proof}

Let us choose $k=2^{r-2}$. The intervals $I_k$ have length $2^{k+1}$. Let us simplify the coefficient from Proposition~\ref{pr:expectedcontraction}, using the inequality $(1-x)^k\ge 1-kx$:
\[\left(\frac{2^{r-1}}{2^r-1}\right)^k=
2^{-k}(1-2^{-r})^{-k}\le 2^{-k}(1-k2^{-r})^{-1}=2^{-k}\frac 43<2^{1-k}.\]
Let us also write
\[\lambda=2^{1-k},\qquad M=3\cdot 2^{k+1},\qquad N=rM\lambda^{-1}=3r\cdot 2^{2k}.\]

\begin{proposition}
\label{pr:setofintervals}
There are samples $I^{(1)}, I^{(2)}, \ldots, I^{(N)}$ of the random interval $I_k$ such that every $w\in\langle a\rangle*B$ satisfies
\[\frac{1}{N}\sum_{i=1}^N\min\{M, T_{I^{(i)}}(w)\}\le 4\lambda |w|= 2^{3-k}|w|.\]
\end{proposition}

\begin{proof}
Sample the $I^{(i)}$ independently, fix a word $w$, and set $Y_i=M^{-1}\min\{M, T_{I^{(i)}}(w)\}\in[0,1]$, so $\E Y_i\le M^{-1}\lambda|w|$ by Proposition~\ref{pr:expectedcontraction}. Since $2^x\le 1+x\le 2^{2x}$ for all $x\in[0,1]$, we have
\[\E(2^{Y_i})\le 1+\E Y_i\le 2^{2\E Y_i}\le 2^{2M^{-1}\lambda|w|}.\]
By independence and Markov's inequality,
\begin{align*}
  \mathbb{P}\Bigl\{\frac1N\sum_{i=1}^N MY_i>4\lambda |w|\Bigr\}&=\mathbb{P}\Bigl\{2^{\sum Y_i}>2^{4M^{-1}\lambda N|w|}\Bigr\}\\
&\le 2^{-4M^{-1}\lambda N|w|}\prod_{i=1}^N\E 2^{Y_i}
\le 2^{-2M^{-1}\lambda N|w|}=2^{-2r|w|}.
\end{align*}
There are $2^{rn}$ words of length $n$ in the generators, so the probability that the inequality of the proposition fails for some word is at most
$\sum_{n\ge1}2^{rn}\cdot2^{-2rn}=1/(2^r-1)<1$.
\end{proof}

\begin{proposition}\label{pr:chain}
Let the set $I^{(1)}, \ldots, I^{(N)}$ of intervals satisfy the conditions of Proposition~\ref{pr:setofintervals}. Then, for every group word $w$, we have
\[\frac{1}{N}\sum_{i=1}^NT_{I^{(i)}}(w)\le (12k+1)\lambda|w|.\]
\end{proposition}

\begin{proof}
Write $n=|w|$. Each interval $I^{(i)}$ has $2^{k+1}$ vertices, so by
Lemma~\ref{lem:durationestimate} the durations of its $w$-traverses sum to at
most $2^{k+1}n$. Hence at most $2^{1-k}n=\lambda n$ of them have duration at
least $2^{2k}$. On the other hand, a traverse crosses the whole interval, so its
duration is at least $2^{k+1}-1\ge 2^k$.

Fix $l$ with $k\le l<2k$. Split $w$ into subwords $w=w_1w_2\ldots w_s$ of length
$2^l$ each, the last one possibly shorter, and set $u_t=w_tw_{t+1}w_{t+2}$,
where $w_t$ is empty for $t>s$. Denote by $T_{i,t}$ the number of $w$-traverses
of $I^{(i)}$ that start in $w_t$ and have duration in $[2^l,2^{l+1})$. Each of
them is contained in $u_t$, so it is a $u_t$-traverse, and therefore
$T_{i,t}\le T_{I^{(i)}}(u_t)$. Moreover, their durations are at least $2^l$ and
sum to at most $2^{k+1}|u_t|\le 3\cdot 2^{k+1}\cdot 2^l$, again by
Lemma~\ref{lem:durationestimate}, so $T_{i,t}\le 3\cdot 2^{k+1}=M$. The
inequality of Proposition~\ref{pr:setofintervals}, applied to the word $u_t$,
then gives
\[\frac 1N\sum_{i=1}^N T_{i,t}\le\frac 1N\sum_{i=1}^N\min\{M,T_{I^{(i)}}(u_t)\}
\le 4\lambda|u_t|.\]
Every letter of $w$ lies in at most three of the words $u_t$, so summing over $t$
shows that the intervals $I^{(i)}$ have on average at most $12\lambda n$
traverses of duration in $[2^l,2^{l+1})$. Summing over the $k$ values of $l$ and
adding the traverses of duration at least $2^{2k}$, we get
\[\frac 1N\sum_{i=1}^N T_{I^{(i)}}(w)\le(12k+1)\lambda n.\qedhere\]
\end{proof}

\begin{theorem}
\label{th:fragmentation}
Let $I^{(1)}, \ldots, I^{(N)}$ be intervals satisfying the conditions of Proposition~\ref{pr:setofintervals}. Construct one interval
\[I=I^{(1)}\edge{\phi}I^{(2)}\edge{\phi}\cdots\edge{\phi}I^{(N)},\]
where $\phi\colon\F_2^r\arr\F_2$ is an arbitrary non-zero homomorphism.

Then
\[T_I(w)\le (12k+1)2^{1-k}|w|\]
for all group words $w$.

The growth $\gamma(n)$ of the group $G_I$  satisfies
\[\limsup_{n\to\infty}\frac{\log\log\gamma(n)}{\log n}\le \alpha_r,\]
where $\lim_{r\to\infty}\alpha_r=\frac 34$.
\end{theorem}

\begin{proof}
Every traverse of $I$ induces traverses of each interval $I^{(i)}$. Since each of these induced traverses uniquely determines the traverse of $I$, we have
\[T_I(w)\le\min_i T_{I^{(i)}}(w)\le\frac 1N\sum_{i=1}^N T_{I^{(i)}}(w)\le (12k+1)2^{1-k}|w|.\]

The number of vertices of $I$ is $d=N2^{k+1}=3r\cdot 2^{3k+1}$. By
Theorem~\ref{th:grestimate}, applied with $\eta=(12k+1)2^{1-k}$, we have
\[\limsup_{n\to\infty}\frac{\log\log\gamma(n)}{\log n}\le\alpha_r
\quad\text{for}\quad
\alpha_r=\frac{\log d}{\log d-\log 2\eta}
=\frac{3k+1+\log_2(3r)}{4k-1+\log_2(3r)-\log_2(12k+1)}.\]
Since $r=\log_2k+2$, the logarithms are negligible compared to $k$, and
$\alpha_r\to 3/4$ as $r\to\infty$.
\end{proof}

For $r=10$ we obtain the bound $\alpha_r\le0.7615$, which is smaller than the corresponding parameter for Grigorchuk's group $\alpha\approx0.7674$.

\section{A $3$-generated example of exponent $3/4$}
We now adapt the construction to obtain a three-generated group.

We use involutions $a, b, c$ with $d:=bc=cb$. Our groups will be quotients of the free product $\langle a\rangle*\langle b, c,d\rangle\cong C_2*(C_2\times C_2)$. We use the generating set $S=\{a, b, c, d\}$.

The graphs $I_k$ are no longer chains. Each has two boundary vertices, called the \emph{left} and \emph{right ends}, interchanged by a symmetry. Only an $a$-edge is incident to each boundary vertex.

Start with a single $a$-edge $I_0$. To construct $I_{k+1}$, join two copies of the same $I_k$ using the following graph.

Fix $r\ge 2$. Let $\xi=(p_1, p_2, \ldots, p_r)$ be a non-zero element of $\F_2^r$. Start with two chains $C_0, C_1$ of length $2r-1$ with edges labelled by alternatively by $a$ and $b$:
\begin{equation}
\label{eq:chainC}
v_1\edge{b} u_1\edge{a} v_2\edge{b} u_2\edge{a}\cdots\edge{a}v_{r-1}\edge{b} u_{r-1}\edge{a} v_r \tikz[baseline=-1ex]{\draw[every loop/.style={-}] (0,0) edge[in=-45,out=45,-,loop] node[right] {$\scriptstyle b$} (0,0);}.
\end{equation}
For every $j=1, \ldots, r$: if $p_j=0$, add $c$-labelled edges connecting $v_j$ to $u_j$ inside both copies of $C_i$, and $d$-labelled loops at $u_j,v_j$; if $p_j=1$, add $c$-labelled edges between $v_j$ of one copy and $u_j$ of the other, and $d$-labelled edges between the $u_j$ and between the $v_j$ of both copies. In the case $j=r$, we assume that $u_r=v_r$; in all cases, the $c,d$ edges cross between $C_0$ and $C_1$ if and only if $p_j=1$. Denote by $C_\xi$ be the resulting graph. It is connected as soon as $\xi\ne 0$.

The graph $I_{k+1}$ is obtained by taking two copies of $I_k$, and connecting them by $C_\xi$ by identifying the two copies of $v_1$ with the right ends of the copies of $I_k$. We get then $|I_{k+1}|=2|I_k|+4r-4$, so $|I_k|=2^{k+1}+(2^k-1)(4r-4)$.
\begin{figure}
\centering
\begin{tikzpicture}[x=1.1cm,y=0.8cm,
    v/.style={circle,fill,inner sep=1.3pt},
    e/.style={circle,draw,fill=white,inner sep=1.5pt},
    l/.style={font=\scriptsize,inner sep=1.5pt},
    every loop/.style={min distance=5mm,looseness=8}]
  % the two chains C_0 (top) and C_1 (bottom), and the two copies of I_k
  \foreach \s/\y in {0/1,1/-1} {
    \foreach \n/\x in {v1/0,u1/1,v2/2,u2/3,vr/5.2}
      \node[v] (\n\s) at (\x,\y) {};
    \coordinate (m\s) at (3.8,\y);
    \coordinate (n\s) at (4.4,\y);
    \node at (4.1,\y) {$\cdots$};
    \node[e] (L\s) at (-2.4,\y) {};
    \draw (L\s) to[out=55,in=125] (v1\s) to[out=-125,in=-55] (L\s);
    \node at (-1.2,\y) {$I_k$};
  }
  % labels of the vertices
  \foreach \n/\t in {v1/v_1,u1/u_1,v2/v_2,u2/u_2,vr/v_r}
    \node[l,above=7pt] at (\n0) {$\t$};
  \node[l,left=3pt] at (L0) {left end};
  \node[l,left=3pt] at (L1) {right end};
  \node[right=8pt] at (vr0) {$C_0$};
  \node[right=8pt] at (vr1) {$C_1$};
  % a-edges
  \foreach \s in {0,1} {
    \draw (u1\s) -- node[l,above] {$a$} (v2\s);
    \draw (u2\s) -- node[l,above] {$a$} (m\s);
    \draw (n\s) -- node[l,above] {$a$} (vr\s);
  }
  % j=1, p_1=0: b and c inside each copy, d-loops
  \draw (v10) to[bend left=28] node[l,above] {$b$} (u10);
  \draw (v10) to[bend right=28] node[l,below] {$c$} (u10);
  \draw (v11) to[bend right=28] node[l,below] {$b$} (u11);
  \draw (v11) to[bend left=28] node[l,above] {$c$} (u11);
  \draw (v10) to[loop below] node[l,below] {$d$} ();
  \draw (u10) to[loop below] node[l,below] {$d$} ();
  \draw (v11) to[loop above] node[l,above] {$d$} ();
  \draw (u11) to[loop above] node[l,above] {$d$} ();
  % j=2, p_2=1: b inside each copy, c and d cross
  \draw (v20) -- node[l,above] {$b$} (u20);
  \draw (v21) -- node[l,below] {$b$} (u21);
  \draw (v20) -- node[l,pos=.2,right=1pt] {$c$} (u21);
  \draw (v21) -- node[l,pos=.2,right=1pt] {$c$} (u20);
  \draw (v20) -- node[l,left] {$d$} (v21);
  \draw (u20) -- node[l,right] {$d$} (u21);
  % j=r, p_r=1: u_r=v_r, so c and d both join the two copies
  \draw (vr0) to[bend right=22] node[l,left] {$c$} (vr1);
  \draw (vr0) to[bend left=22] node[l,right] {$d$} (vr1);
  % the values of p_j
  \node[l] at (0.5,-2.1) {$p_1=0$};
  \node[l] at (2.5,-2.1) {$p_2=1$};
  \node[l] at (5.2,-2.1) {$p_r=1$};
\end{tikzpicture}
\caption{The graph $I_{k+1}$: two copies of $I_k$ joined by $C_\xi$, here with
  $\xi=(0,1,\ldots,1)$. The white vertices are the ends of $I_{k+1}$.}
\end{figure}
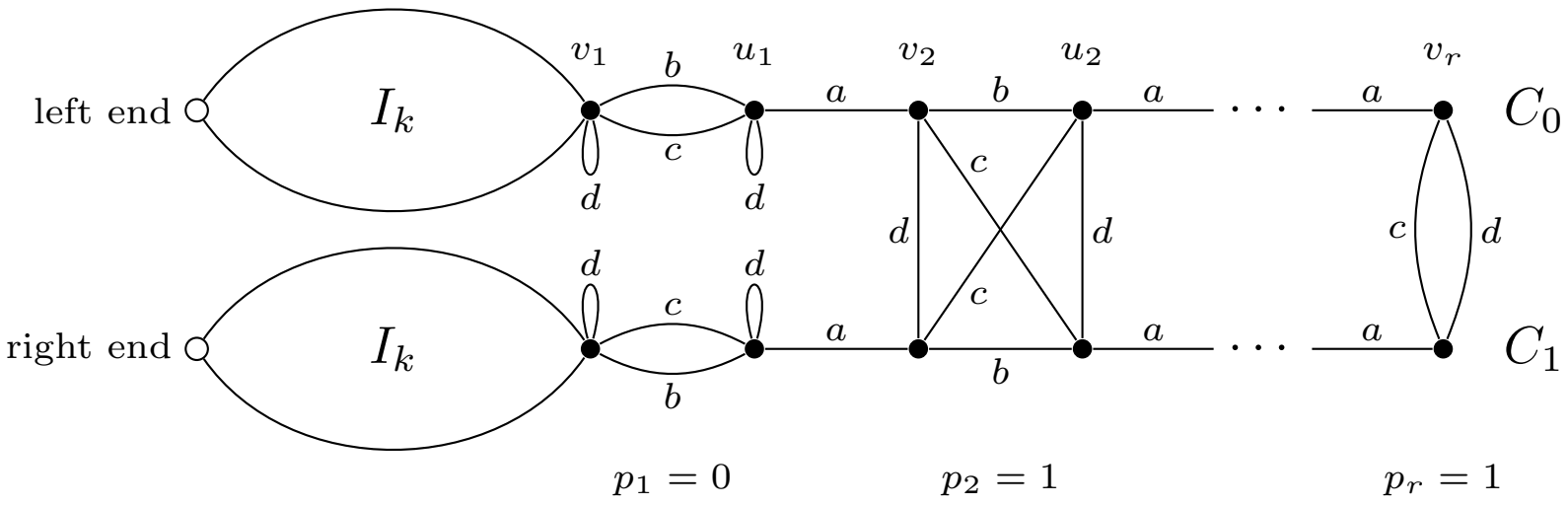

We choose $\xi$ independently and uniformly from $\F_2^r\setminus\{0\}$ at each step. For a word $w\in S^*$, let $T_{I_k}(w)$ be the number of $w$-traverses of $I_k$ from the left end of $I_k$ to its right end.

\begin{proposition}
\label{pr:expectedcontraction2}
For every word $w\in\langle a\rangle*\langle b, c\rangle$, we have
\[\E(T_{I_k}(w))\le \left(\frac{2^{r-1}}{2^r-1}\right)^k|w|.\]
\end{proposition}

\begin{proof}
We use a similar argument to the proof of Proposition~\ref{pr:expectedcontraction}. Let $C$ be the chain~\eqref{eq:chainC}.  Consider the graph $\Gamma$ obtained from $C\times\F_2^r$ by adding $c$-labelled edges from $(v_i, \zeta)$ to $(u_i, \zeta+\delta_i)$ and $d$-labelled edges between $(u_i,\zeta)$ and $(u_i,\zeta+\delta_i)$ and between $(v_i,\zeta)$ and $(v_i,\zeta+\delta_i)$, where $\delta_i$ is the $i$th stardard basis vector of $\F_2^r$. We also assume that $u_r=v_r$, as above. Then, for $\xi=(p_1, p_2, \ldots, p_r)$, the linear form $(x_1, x_2, \ldots, x_r)\mapsto p_1x_1+p_2x_2+\cdots+p_rx_r$ defines a covering map $\Gamma\arr C_\xi$.

Let $\widetilde I_k$ be the graph obtained from $I_{k-1}\times\F_2^r\sqcup\Gamma$ by attaching copies of the right end of $I_{k-1}\times\{\zeta\}$ to the vertex $(v_1,\zeta)$ in $\Gamma$. The same arguments as in the proof of Proposition~\ref{pr:expectedcontraction} apply.
\end{proof}

Same as in the previous section, set $k=2^{r-2}$, so we can use the estimate $\lambda|w|$ for the expectation in Proposition~\ref{pr:expectedcontraction2}. Choose again
\[M=3|I_k|,\qquad N=2M\lambda^{-1}.\]

\begin{proposition}
\label{pr:setofintervals2}
There is a set of samples $I^{(1)}, I^{(2)}, \ldots, I^{(N)}$ of graphs $I_k$ such that for every word $w$ we have
\[\frac 1N\sum_{i=1}^N\min\{M, T_{I^{(i)}}(w)\}\le 4\lambda |w|.\]
\end{proposition}

\begin{proof}
The same arguments as in the proof of Proposition~\ref{pr:setofintervals} give
\[\mathbb{P}\Big\{\frac 1N\sum_{i=1}\min\{M, T_{I^{(i)}}(w)\}>4\lambda|w|\Big\}\le 2^{-2NM^{-1}\lambda |w|}=2^{-4|w|}.\]
Since there are at most $2^{2n}$ words $w$ of length $n$, the probability that for some word of length $n$ the above event happens is at most $2^{-2n}$. It follows that the probability of failure for any word is less than 1, and the proof is finished.
\end{proof}

\begin{proposition}\label{pr:chain2}
Let the set of graphs $I^{(1)}, I^{(2)}, \ldots, I^{(N)}$ satisfy the conditions of Proposition~\ref{pr:setofintervals2}. Then, for every word $w$, we have
\[\frac 1N\sum_{i=1}^NT_{I^{(i)}}(w)\le (36k+1)\lambda|w|.\]
\end{proposition}

\begin{proof}
The number of vertices of $I_k$ is $2^{k+1}+4(2^k-1)(r-1)$. Since $r-1\le 2^{r-2}=k\le 2^{k-1}$ for all $r\ge 1$, we can estimate
\[2^{k+1}+4(2^k-1)(r-1)\le 2^{k+1}+4(2^k-1)k\le 2^{k+1}+4(2^k-1)2^{k-1}=2^{2k+1}.\]

It follows that the number of traverses of duration $\ge 2^{3k}$ is at most $2^{1-k}|w|=\lambda|w|$. The rest of the proof is the same as for Proposition~\ref{pr:chain}, except that we are considering scales $0\le l< 3k$, which leads to the coefficient $36k+1$, instead of $12k+1$.
\end{proof}

Let us connect the graphs $I^{(1)}, I^{(2)}, \ldots, I^{(N)}$ consecutively:
\[\Delta_r=I^{(1)}\edge{b}I^{(2)}\edge{b}\cdots\edge{b}I^{(N)},\]
by connecting the right end of $I^{(i)}$ to the left end of $I^{(i+1)}$ by $b$- and $c$-edges, with $d$-loops at these ends.  Let $\mathsf{X}_r$ be the set of vertices of this graph.

Consider the dual Moore diagram constructed from $\Delta_r$ by adding loops labelled by $(b, a), (c, a),(d,1)$ at the left end, and loops labelled by $(b, b), (c, c),(d,d)$ at the right end. 

Then the same arguments as in the proof of Theorem~\ref{th:grestimate} show that for every group word $g$, the lengths $g|_x$ of the sections after cancellations in the group $\{1, a\}*\{1, b, c, d\}$ satisfy
\[\sum_{x\in\mathsf{X}_r}|g|_x|\le \eta_r|g|+2|\mathsf{X}_r|\]
for $\eta_r=2(36k+1)\lambda=(72k+2)2^{1-k}$.

Denote $\alpha_r=\frac{\log|\mathsf{X}_r|}{\log|\mathsf{X}_r|-\log\eta_r}$.
We have
\[|\mathsf{X}_r|=N|I_k|=6|I_k|^2\lambda^{-1}=6\left(2^{k+1}+(2^{k+2}-4)(r-1)\right)^2\cdot 2^{k-1},\]
which also gives
\begin{equation}
\label{eq:3quaterslimit}
\lim_{r\to\infty}\alpha_r=\frac 34.
\end{equation}

\begin{theorem}
Let $(r_i)_{i\ge1}$ be a sequence of integers $r_i\ge6$ tending to infinity, such
that $2^{r_m}=o\bigl(\sum_{i<m}2^{r_i}\bigr)$ as $m\to\infty$; for example, the
non-decreasing sequence in which each $r\ge6$ appears $r$ times. Then the growth
of the group $G$ defined by the sequence $\Delta_{r_i}$ satisfies
\[\limsup_{n\to\infty}\frac{\log\log\gamma(n)}{\log n}\le\frac34.\]
\end{theorem}

\begin{proof}
Write $d_i=|\mathsf X_{r_i}|$ and $\eta_i=\eta_{r_i}\le1/2$, and set $D_m=d_1\cdots d_m$
and $H_m=\eta_1\cdots\eta_m$.

Denote by $G_m$ the group defined by the sequence $(\Delta_{r_i})_{i\ge m}$, with generating set identified with $S$, so
that $G=G_1$ and the sections of elements of $G_m$ belong to $G_{m+1}$; each $G_m$ acts on $\mathsf{X}_{r_m}\times\mathsf{X}_{r_{m+1}}\times\cdots$, and the dual Moore diagram $\Delta_{r_m}$ gives the action of $S$ on $\mathsf{X}_{r_m}$ and their sections respectively as first and second half of the labels.

Every $g\in G_m$ satisfies $\sum_{x\in\mathsf X_{r_m}}|g|_x|\le\eta_m|g|+2d_m$. By induction on $m$, the sections of an element $g\in G$ of length at most $n$ at the $D_m$ words
$v\in\mathsf X_{r_1}\times\cdots\times\mathsf X_{r_m}$ satisfy
\[\sum_v|g|_v|\le H_mn+2\sum_{j=1}^mD_j\,\eta_{j+1}\cdots\eta_m\le H_mn+3D_m,\]
since $D_j\,\eta_{j+1}\cdots\eta_m\le4^{j-m}D_m$.

The element $g$ is determined by the permutation it induces on these $D_m$ words
and by its sections at them. A tuple of $D_m$ elements of $G_{m+1}$ of total
length at most $L$ is encoded by a word of length $L+D_m$ in $S$ and a separating
symbol, so there are at most $5^{L+D_m}$ such tuples. Therefore
\[\gamma(n)\le D_m!\cdot5^{H_mn+4D_m}\quad\text{for all }m.\]
Let $m$ be minimal such that $D_m\ge H_mn$; it tends to infinity with $n$. Then
$\gamma(n)\le(5^5D_m)^{D_m}$, and $D_{m-1}<H_{m-1}n$ as soon as $m\ge2$.

Set $\beta_m=\log D_m/\log(D_m/H_m)$. This is a weighted mean of the numbers
$\alpha_{r_i}$ for $i\le m$, with weights $\log(d_i/\eta_i)$, so
$\beta_m\to3/4$ by~\eqref{eq:3quaterslimit}. We get
\[D_m=d_m\Bigl(\frac{D_{m-1}}{H_{m-1}}\Bigr)^{\beta_{m-1}}<d_mn^{\beta_{m-1}}.\]
Both $\log d_r$ and $\log(d_r/\eta_r)$ are comparable to $2^r$, so the hypothesis
on $(r_i)$ gives \[\log d_m=o\bigl(\log(D_{m-1}/H_{m-1})\bigr)=o(\log n).\] Hence
\[\log\log\gamma(n)\le\log D_m+\log\log(5^5D_m)
\le\bigl(\tfrac34+o(1)\bigr)\log n.\qedhere\]
\end{proof}

\end{document}